\documentclass[letterpaper,11pt]{amsart}
\usepackage{amsmath,amsthm,amssymb,amsfonts,enumerate,color,hyperref,esint, graphicx, pgf,tikz}
\usepackage{hyperref}

\usepackage{amssymb,amsfonts}
\usepackage[all,arc]{xy}
\usepackage{enumerate}
\usepackage{comment}
\usepackage{mathrsfs}
\usepackage[makeroom]{cancel}
\usepackage{orcidlink}
\usepackage{enumitem}
\usepackage{tikz-cd}

\usepackage{mathtools}
\usepackage{esint}

\newtheorem{thm}{Theorem}[section]
\newtheorem{cor}[thm]{Corollary}
\newtheorem{prop}[thm]{Proposition}
\newtheorem{lem}[thm]{Lemma}

\theoremstyle{definition}

\theoremstyle{remark}

\newcommand{\eps}{{\varepsilon}}

\newcommand{\RR}{{\mathbb R}}

\def\phi{\varphi}

\def\eps{\epsilon }

\def\D{\partial }
\newcommand\adots{\mathinner{\mkern2mu\raise1pt\hbox{.}
\mkern3mu\raise4pt\hbox{.}\mkern1mu\raise7pt\hbox{.}}}

\renewcommand{\div}{{\rm div}}

\renewenvironment{align}{
    \begin{equation}
    \begin{aligned}
	}
	{
    \end{aligned}
    \end{equation}
    \ignorespacesafterend
}

\numberwithin{equation}{section}
\mathtoolsset{showonlyrefs=true}

\title{Singular Alt-Phillips Minimizers in Dimension Eight}

\author[A.~Zahl]{Alvis Zahl \orcidlink{0000-0001-6390-5913}}
    \address{Alvis Zahl. School of Mathematical and Statistical Sciences\\
    Arizona State University\\
901 S Palm Walk, Tempe, AZ 85287, USA}
    \email{azahl@asu.edu}


\thanks{Alvis Zahl, School of Mathematical and Statistical Sciences, Arizona State University, 901 S Palm Walk,
Tempe, AZ 85287, USA. \emph{Email:} azahl@asu.edu ORCiD: 0000-0001-6390-5913}

\calclayout

\begin{document}

\begin{abstract}
For $\gamma>-2$ sufficiently close to $-2$, we construct a homogeneous global minimizer of the Alt-Phillips functional 
\[
J_\gamma(u,\Omega)=\int_\Omega
\left(|\nabla u|^2+u^\gamma\chi_{\{u>0\}}\right)dx
\]
in $\RR^8$ whose free boundary is singular at the origin. The free boundary is a cone and converges to the Simons cone as $\gamma \rightarrow -2$. Together with the regularity result of De Silva and Savin, this shows that eight is the
lowest dimension in which singular minimizers exist in this
regime.
\end{abstract}
\maketitle

\section{Introduction}
Let $\Omega$ be a bounded domain in $\RR^n$. In this paper we study the Alt-Phillips functional
\begin{equation} \label{problem}
J_\gamma(u,\Omega) = \int_\Omega \left(|\nabla u|^2 + u^\gamma \chi_{\{u>0\}}\right) dx,
\end{equation}
where $u \in H^1(\Omega)$, $u \geq 0$, and $\gamma \in (-2,2)$.

A nonnegative minimizer $u$ of \eqref{problem} satisfies
the Euler-Lagrange equation
\begin{equation}\label{pde}
\Delta u = \frac{\gamma}{2}u^{\gamma-1}
\quad \hbox{in } \{u>0\}\cap\Omega.
\end{equation}
The natural scaling of \eqref{pde} is given by
\begin{equation}\nonumber
u_r(x) = \frac{u(rx)}{r^\beta}, \qquad
\beta = \frac{2}{2-\gamma}.
\end{equation}

The Alt-Phillips problem was originally studied by Phillips
\cite{Phillips1983} and Alt and Phillips \cite{AltPhillips}.
It interpolates between the Bernoulli problem ($\gamma=0$)
and the obstacle problem ($\gamma=1$). The range
$-2<\gamma<0$ was studied by De Silva and Savin
\cite{DeSilvaSavin,DeSilvaSavinCompactness,DeSilvaSavinDensity}.
In particular, they showed that as $\gamma\rightarrow -2$,
the free boundaries of minimizers converge, up to a subsequence, to a minimal surface.

A natural question is to determine the lowest dimension in
which singular minimizers exist. For the Bernoulli problem,
the regularity of the free boundary in dimensions $n=2,3,4$
was established by Alt and Caffarelli \cite{AltCaffarelli},
Caffarelli, Jerison and Kenig \cite{CJK} and Jerison and
Savin \cite{JerisonSavin}, respectively. On the other hand,
De Silva and Jerison \cite{DeSilvaJerison} constructed a
singular minimizing cone in dimension $n=7$. The remaining
cases $n=5,6$ were recently settled in
\cite{OpenAIBernoulli}.

For $0<\gamma<1$, Savin and Yu \cite{SavinYuCones}
constructed singular minimizing cones in dimension $n\geq 3$
for $\gamma$ sufficiently close to $1$. More recently,
Fern\'andez-Real \cite{FernandezReal3D} established the
regularity of the free boundary in dimension three for
$0<\gamma\leq 2/3$. We also refer the reader to
\cite{CarducciTortoneCones,KarakhanyanSanzPerela}
for recent developments in this direction. For
$1\leq\gamma<2$, singular minimizers exist even in
dimension one by convexity of the functional.

For the negative range, De Silva and Savin
\cite{DeSilvaSavinCompactness} showed that the free boundary
of a minimizer is regular in dimension $n\leq 7$ for $\gamma$
sufficiently close to $-2$, and in dimension $n\leq 4$ for
$\gamma$ sufficiently close to $0$. 

It is well known that the Simons cone \cite{BDG} 
\begin{equation}\nonumber
    \{(x,y)\in\RR^4\times\RR^4: |x|=|y|\}
\end{equation}
is area minimizing in $\RR^8$. In view of the
convergence to minimal surfaces, it is natural to ask whether
the dimension bound $n\leq 7$ is sharp. We note that the
convergence itself does not exclude the possibility that
the free boundaries of minimizers are regular for each
$\gamma>-2$ and develop singularities in the limit.

In this paper we construct a singular global minimizer in dimension $n=8$. This settles the critical dimension for the Alt-Phillips problem when $\gamma$ is close to $-2$.

We also refer the reader to \cite{AllenKriventsovShahgholian,FotouhiKoch,
WuYu,ZahlFullyNonlinear}
for regularity results concerning various generalizations
of the Alt-Phillips problem.

For $(x,y)\in\RR^4\times\RR^4$, we write
$\rho=(|x|^2+|y|^2)^{1/2}$. The main result of the paper is the following theorem.

\begin{thm}\label{ThmA}
There exists $\eta_0>0$ such that for every $\gamma\in(-2,-2+\eta_0)$, there exists a $\beta$-homogeneous global minimizer $u$ of \eqref{problem} in $\RR^8$, invariant under $O(4)\times O(4)$, such that
\begin{equation}\label{cone}
\{u>0\} = \{(x,y): |y| < |x|\tan L\}, \qquad 0 \leq L-\frac{\pi}{4} \leq C(2+\gamma),
\end{equation}
where $C$ is independent of $\gamma$. Moreover, there exists $c>0$ independent of $\gamma$ such that for every ball $B\subset\RR^8$ and every $v\geq 0$ with $v-u\in H^1_0(B)$, we have
\begin{equation}\label{energyestimate}
J_\gamma(v,B)-J_\gamma(u,B) \geq c\beta\int_B \frac{|v-u|^2}{\rho^2}.
\end{equation}
\end{thm}

In particular, the free boundary of $u$ is singular at the
origin and converges to the Simons cone as $\gamma\rightarrow -2$.
Together with the regularity result of
\cite{DeSilvaSavinCompactness}, this shows that eight is the
lowest dimension in which singular minimizers exist for
$\gamma$ sufficiently close to $-2$.

We briefly explain the proof of Theorem \ref{ThmA}.
In Section \ref{sec:homogeneous}, for each opening $L \in [\pi/4,\pi/4+\delta]$, we construct a homogeneous solution
$u_L$ to \eqref{pde} in the cone
$\{|y|<|x|\tan L\}$ which vanishes continuously on its
boundary.

We then use the free boundary condition to determine $L$. In particular, we compute the first variation of $J_\gamma$ with respect to inner variations. Although $|\nabla u_L|^2$ and $u_L^\gamma$ are both unbounded near the free boundary, their difference has a finite limit at each free boundary point away from the origin. We show that one can choose $L$ so that this limit is zero and obtain the estimate in \eqref{cone}. This is carried out in Section \ref{sec:freeboundary}.

The main difficulty of the paper is to show that the solution obtained
this way is  a global minimizer. For $w=\beta u^{1/\beta}$, since $\nabla w$ approaches the interior unit normal at the free boundary away from the origin, we approximate $\nabla w$ by a unit vector field near the free boundary. In particular, we construct two bounded vector fields $N$ and $D$ in $\RR^8$
such that
\begin{equation}\nonumber
    \nabla w = N+\frac{w}{\rho}D \quad\hbox{in }\{u>0\},
    \qquad |N|=1.
\end{equation}

In Section \ref{sec:comparison}, by completing the square in \eqref{problem}, we derive sufficient conditions on $N$ and $D$ for \eqref{energyestimate}
to hold.

We notice that once $N$ is chosen, $D$ is determined in
$\{u>0\}$. Since the positivity set of a competitor
is not necessarily contained in $\{u>0\}$, we also need to
extend $D$ to $\{u=0\}$. To do so, we need a second order
expansion of $w$ near the free boundary, which is established
in Section \ref{sec:expansion}. Finally, in Section
\ref{sec:fields} we construct the two vector fields and
complete the proof of Theorem \ref{ThmA}.

We remark how dimension eight enters our argument.
The choice of $N$ is motivated by the quantitative calibration of the
Simons cone as in \cite{DePhilippisMaggi}. In the limiting case $\gamma = -2$, we look for
a unit vector field whose divergence changes sign across
the cone and vanishes linearly there. Let
$n$ be even, $(x,y) \in \RR^{n/2} \times \RR^{n/2}$ and take
\begin{equation}\nonumber
    N = \frac{\nabla F}{|\nabla F|}, \qquad
    F = \rho^{2\ell-2}(|x|^2-|y|^2).
\end{equation}
In Section \ref{sec:fields},  we will see that the desired
sign and linear growth near the cone require
\begin{equation}\nonumber
    (n-1)\ell-(n-2)-2\ell^2>0.
\end{equation}
The above inequality admits no solution for
$3\leq n\leq 7$, while for $n=8$ the left hand side
attains its maximum $1/8$ at $\ell=7/4$.

\section{Homogeneous Solutions}\label{sec:homogeneous}

We look for $\beta$-homogeneous solutions to \eqref{pde} in $\RR^8$
which are invariant under the action of $O(4)\times O(4)$.
For $(x,y)\in\RR^4\times\RR^4$, let $\rho=(|x|^2+|y|^2)^{1/2}$
and for $\rho>0$ write
\begin{equation}
|x|=\rho\cos\theta, \quad |y|=\rho\sin\theta, \quad 0\leq\theta\leq\pi/2.
\end{equation}
For $L\in(0,\pi/2)$, denote
\begin{equation}\nonumber
\Omega_L = \{\rho>0,~\theta<L\}, \qquad D_L = \Omega_L\cap\mathbb S^7.
\end{equation}

Let $k=-\gamma/2=(1-\beta)/\beta$. For each $L$ we look for solutions to
\begin{equation} \label{pde1}
\Delta u_L = -k u_L^{\gamma -1} \text{ in } \Omega_L
\end{equation}
of the form
\begin{equation}\label{homogeneous}
u_L(x,y) = \begin{cases}
\rho^\beta f_L(\theta) & \hbox{in }\Omega_L,\\
0 & \hbox{otherwise}.
\end{cases}
\end{equation}
By homogeneity, it suffices to determine the restriction of
$u_L$ to $\mathbb S^7$. Parametrizing $\mathbb S^7$ by
\begin{equation}
((\cos\theta) \xi,(\sin\theta)\zeta),\qquad \xi,\zeta\in\mathbb S^3,
\end{equation}
we have
\begin{equation}\nonumber
dS = p(\theta)d\theta dS_\xi dS_\zeta,\qquad p(\theta)=\sin^3\theta\cos^3\theta.
\end{equation}
For a function $f(\theta)$,
\begin{equation}\nonumber
\Delta_S f = \frac{1}{p}(pf')' = f''+af', \qquad a(\theta)=\frac{p'(\theta)}{p(\theta)}=6\cot(2\theta).
\end{equation}
Here $\Delta_S$ denotes the Laplace-Beltrami operator on $\mathbb S^7$. Let
\begin{equation}\nonumber
\lambda=\beta(\beta+6),\qquad
\eps=2\beta-1=\frac{2+\gamma}{2-\gamma}.
\end{equation}
Since $\Delta(\rho^\beta f)=\rho^{\beta-2}(\Delta_S f+\lambda f)$ and $\beta-2=\beta(\gamma-1)$, we are led to the following boundary value problem
\begin{align}\label{angular}
\begin{cases}
-f''-6\cot(2\theta)f'-\lambda f = kf^{\gamma-1} & \hbox{in }(0,L),\\
f'(0)=0, \qquad f(L)=0.
\end{cases}
\end{align}

Take $L\in I=[\pi/4,\pi/4+\delta]$, with $0<\delta\leq 1/40$ to be chosen below, and $\gamma\in(-2,-2+\eta_0)$. We take $\eta_0$ sufficiently small so that $\beta\leq 3/5$. Unless otherwise specified, $c,C$ are positive constants independent of $L$ and $\gamma$, which may vary from line to line. We write $f\sim g$ if $cg\leq f\leq Cg$.

We proceed to study the ODE \eqref{angular} by the direct method of the calculus of variations. Let $\psi_L(\theta)=\cos(2\theta)-\cos(2L)$. Consider the minimization problem
\begin{equation}\label{spherical}
\min_{v\in H^1_0(D_L)}\mathcal J_L(v),
\end{equation}
where
\begin{align}\nonumber
&\mathcal J_L(v) =   Q(v)+\int_{D_L} V(v)dS,\\
& Q(v)=\int_{D_L} \left(|\nabla_S v|^2-\lambda v^2\right)dS,\\
&V(t)=\begin{cases}t^\gamma & t>0,\\ +\infty & t\leq 0.\end{cases}
\end{align}
We note that in \eqref{spherical} we require $v>0$ a.e. in $D_L$ for the energy to be finite, as the positivity set has already been prescribed.

\begin{lem}\label{coercivity}
For every $v\in H^1_0(D_L)$, we have
\begin{equation}\label{poincare}
5\int_{D_L}v^2 dS\leq \int_{D_L}|\nabla_S v|^2 dS.
\end{equation}
Moreover, \eqref{spherical} admits a unique minimizer which is invariant under $O(4)\times O(4)$.
\end{lem}

\begin{proof}
Let $X=\cos(2\theta)$ and $P=1+4X-X^2$. Since $X=|x|^2-|y|^2$ on $\mathbb S^7$, $P$ is smooth even at $\theta=0$. We have $\Delta_S X=-16X$ and $|\nabla_S X|^2=4(1-X^2)$. Thus
\begin{equation}\label{positiveP}
-\Delta_S P-5P = 3+44X-35X^2 \geq 0,
\end{equation}
where the last inequality follows by checking the two endpoints of $[-1/20,1]$, since $X\geq-\sin(2\delta)\geq-1/20$ in $D_L$. Also $1/2\leq P\leq 4$.

For $v\in C_c^\infty(D_L)$, integrating by parts, we have
\begin{align}\nonumber
\int_{D_L}|\nabla_S v|^2dS
&=\int_{D_L}P^2\left|\nabla_S\left(\frac{v}{P}\right)\right|^2dS
+\int_{D_L}\nabla_S P\cdot\nabla_S\left(\frac{v^2}{P}\right)dS\\
&=\int_{D_L}P^2\left|\nabla_S\left(\frac{v}{P}\right)\right|^2dS
-\int_{D_L}\frac{\Delta_S P}{P}v^2dS.
\end{align}
Thus by \eqref{positiveP},
\begin{equation}\nonumber
5\int_{D_L}v^2dS\leq -\int_{D_L}\frac{\Delta_S P}{P}v^2dS
\leq \int_{D_L}|\nabla_S v|^2dS.
\end{equation}
By density, this proves \eqref{poincare} for every $v\in H^1_0(D_L)$.

Since $\lambda=\beta(\beta+6)\leq 99/25<5$, it follows from \eqref{poincare} that
\begin{equation}\nonumber
Q(v)\geq \left(1-\frac{\lambda}{5}\right)
\int_{D_L}|\nabla_S v|^2dS
\geq c\|v\|_{H^1(D_L)}^2.
\end{equation}
On the other hand, we claim that $\psi_L^\beta\in H^1_0(D_L)$
and $\mathcal J_L(\psi_L^\beta)<\infty$. Indeed, for $\theta$
sufficiently close to $L$, we have $\psi_L(\theta)\sim L-\theta$. Thus
\begin{align}\nonumber
|\nabla_S\psi_L^\beta|^2+(\psi_L^\beta)^\gamma
&=\beta^2\psi_L^{2\beta-2}|\nabla_S\psi_L|^2+\psi_L^{\beta\gamma}\\
&\leq C(L-\theta)^{2\beta-2},
\end{align}
which is integrable since $2\beta-2=\beta\gamma>-1$.
Moreover, $\psi_L^\beta$ is continuous up to $\D D_L$
and vanishes on $\D D_L$, which proves the claim.

Let $\{v_j\}$ be a minimizing sequence for \eqref{spherical}.
By the above discussion, we may assume that
\begin{equation}\nonumber
c\|v_j\|_{H^1(D_L)}^2\leq Q(v_j)\leq \mathcal J_L(v_j)
\leq \mathcal J_L(\psi_L^\beta)+1.
\end{equation}
Passing to a subsequence, there exists some $v\in H^1_0(D_L)$
such that $v_j$ converges to $v$ weakly in $H^1_0(D_L)$, strongly in
$L^2(D_L)$ and a.e. in $D_L$. By the weak lower semicontinuity of the
Dirichlet integral, the strong convergence in $L^2(D_L)$ and Fatou's
lemma applied to $V(v_j)$, we have
\begin{equation}\nonumber
\mathcal J_L(v)\leq \liminf_{j\rightarrow\infty}\mathcal J_L(v_j)
=\inf_{w\in H^1_0(D_L)}\mathcal J_L(w).
\end{equation}
Therefore $v$ is a minimizer of \eqref{spherical}. Since $Q$ is positive
definite and $V$ is convex, $\mathcal J_L$ is strictly convex on the
set of functions with finite energy, which gives uniqueness.

Finally, for any $A,B\in O(4)$, the function $(x,y)\mapsto v(Ax,By)$
is also a minimizer of \eqref{spherical}. By uniqueness, $v$ is
invariant under the action of $O(4)\times O(4)$.
\end{proof}

We denote the minimizer in Lemma \ref{coercivity} by $f_L$.
With a slight abuse of notation we also write $f_L(\theta)$ for the
corresponding function of $\theta$.

\begin{lem}\label{barriers}
For $\delta$ and $\eta_0$ sufficiently small, we have
\begin{equation}\label{barrier}
\frac14\psi_L^\beta \leq f_L \leq 2\psi_L^\beta \quad\hbox{a.e. in }D_L.
\end{equation}
For $L=\pi/4$, we moreover have
\begin{equation}\label{sharpbarrier}
f_L(\theta) \leq (2\beta)^{-\beta}\cos^\beta(2\theta) \quad\hbox{a.e. in }D_L.
\end{equation}
\end{lem}

\begin{proof}
We write $f=f_L$, $\psi=\psi_L$ and let $v=A\psi^\beta$, $A>0$. We compute
\begin{equation}\label{residual}
R(v):=-\Delta_S v-\lambda v-kv^{\gamma-1}
=\psi^{\beta-2}(AB-kA^{\gamma-1}),
\end{equation}
where
\begin{equation}\nonumber
B=4\beta(1-\beta)(1-X^2)+16\beta\psi X-\lambda\psi^2, \qquad X=\cos(2\theta).
\end{equation}

When $\beta=1/2$ and $L=\pi/4$, we have
$\psi=X$ and
\begin{equation}\nonumber
B=1+\frac{15}{4}X^2.
\end{equation}
Taking $\delta$ and $\eta_0$ sufficiently small, by
continuity we have
\begin{equation}\nonumber
\frac12\leq B\leq 5
\end{equation}
for all $X\in[-1,1]$. Since $2/3\leq k<1$, taking $A=1/4$
and $A=2$ respectively in \eqref{residual}, we obtain
\begin{equation}\nonumber
R\left(\frac14\psi^\beta\right)\leq 0,\qquad
R(2\psi^\beta)\geq 0.
\end{equation}

We now compare the above two functions with $f$ using
the minimality of $f$. To this end, we first show that
for any $w\in H^1_0(D_L)$, we have
\begin{equation}\label{pairing}
\int_{D_L}R(v)w\,dS
=\int_{D_L}\left(\nabla_S v\cdot\nabla_S w
-\lambda vw-kv^{\gamma-1}w\right)dS.
\end{equation}
For $w\in C_c^\infty(D_L)$, the above equality follows
directly from integration by parts. To pass to the limit
by approximation, we note that for $h=L-\theta$ sufficiently
small, by \eqref{residual} we have
\begin{equation}\nonumber
|R(v)|+v^{\gamma-1}\leq C_A h^{\beta-2}.
\end{equation}
We claim that
\begin{equation}\label{hardy}
\left\|\frac{w}{h}\right\|_{L^2(D_L)}
\leq C\|w\|_{H^1(D_L)}
\end{equation}
for every $w\in H^1_0(D_L)$.

Indeed, let $w\in C_c^\infty(D_L)$. For fixed
$\xi,\zeta\in\mathbb S^3$ and $r>0$ sufficiently small,
integrating by parts, we have
\begin{align}\nonumber
\int_0^r\frac{w^2}{h^2}dh
&=-\frac{w^2(r)}{r}+2\int_0^r\frac{ww_h}{h}dh\\
&\leq 2\left(\int_0^r\frac{w^2}{h^2}dh\right)^{1/2}
\left(\int_0^r w_h^2dh\right)^{1/2}.
\end{align}
Thus,
\begin{equation}\nonumber
\int_0^r\frac{w^2}{h^2}dh\leq 4\int_0^r w_h^2dh.
\end{equation}
Since $p(L-h)\sim 1$ for $0<h<r$, integrating the above
inequality in $\xi$ and $\zeta$, we obtain
\begin{equation}\nonumber
\int_{D_L\cap\{h<r\}}\frac{w^2}{h^2}dS
\leq C\int_{D_L}|\nabla_S w|^2dS.
\end{equation}
On the other hand,
\begin{equation}\nonumber
\int_{D_L\cap\{h\geq r\}}\frac{w^2}{h^2}dS
\leq \frac{1}{r^2}\int_{D_L}w^2dS.
\end{equation}
Combining the above two inequalities and using density,
we obtain \eqref{hardy}.

By H\"older's inequality and \eqref{hardy},
\begin{align}\nonumber
\int_{D_L}h^{\beta-2}|w|dS
&\leq \|h^{\beta-1}\|_{L^2(D_L)}
\left\|\frac{w}{h}\right\|_{L^2(D_L)}\\
&\leq C_\beta\|w\|_{H^1(D_L)},
\end{align}
where we used that $2\beta-2>-1$. This proves
\eqref{pairing} by approximation.

Let $v=\psi^\beta/4$ and $w=(v-f)^+$. Since $f\vee v=f+w$ and $f\wedge v=v-w$, we have
\begin{align}\nonumber
0 &\leq \mathcal J_L(f+w)-\mathcal J_L(f)\\
&=\mathcal J_L(v)-\mathcal J_L(v-w)\\
&\leq 2\int_{D_L} R(v)w\,dS-Q(w)\leq -Q(w).
\end{align}
Here the equality follows by interchanging $f$ and $v$ on $\{v>f\}$, and we used $V(v-w)\geq V(v)-V'(v)w$ and \eqref{pairing} in the second inequality. Hence $w=0$ by Lemma \ref{coercivity}. Similarly, if $R(v)\geq 0$, taking $w=(f-v)^+$ we have
\begin{equation}\nonumber
0\leq \mathcal J_L(f-w)-\mathcal J_L(f)
=\mathcal J_L(v)-\mathcal J_L(v+w)
\leq -2\int_{D_L} R(v)w\,dS-Q(w),
\end{equation}
which gives $f\leq v$. Taking $v=2\psi^\beta$ proves \eqref{barrier}.

Finally, when $L=\pi/4$,
\begin{equation}\nonumber
B = 4\beta(1-\beta)+(6\beta+3\beta^2)X^2 \geq 4\beta(1-\beta).
\end{equation}
Taking $A=(2\beta)^{-\beta}$, we have $A^{2-\gamma}=k/(4\beta(1-\beta))$. Therefore, $R(v)\geq 0$ and the same argument gives \eqref{sharpbarrier}.
\end{proof}

\begin{prop}\label{profile}
For each $L\in I$, \eqref{angular} admits a unique positive solution $f_L\in C^\infty([0,L))\cap C([0,L])$, given by the minimizer of \eqref{spherical}. Moreover, $f_L'<0$ in $(0,L)$ and there exists $h_0>0$ independent of $L$ and $\gamma$ such that for $0<h<h_0$, 
\begin{align}\label{profileestimate}
f_L(L-h)&\sim h^\beta,\\ -f'_L(L-h)&\sim h^{\beta-1}.
\end{align}
The function $u_L$ given by \eqref{homogeneous} belongs to $H^1_{\rm loc}(\RR^8)\cap C(\RR^8)$, has locally finite energy and satisfies \eqref{pde1} in $\Omega_L$.
\end{prop}

\begin{proof}
Let $f=f_L$ be the minimizer of \eqref{spherical}. By Lemma
\ref{barriers}, $f$ is bounded away from zero on compact
subsets of $D_L$. For any $\phi\in C_c^\infty(D_L)$
and $|t|$ sufficiently small, $f+t\phi$ is bounded away
from zero on the support of $\phi$. Since $f$ is a minimizer, we have
\begin{equation}\nonumber
\frac{d}{dt}\mathcal J_L(f+t\phi)\bigg|_{t=0} =  0,
\end{equation}
that is,
\begin{equation}\nonumber
\int_{D_L}(\nabla_S f\cdot\nabla_S\phi-\lambda f\phi)dS
= k\int_{D_L}f^{\gamma-1}\phi\,dS.
\end{equation}
Hence $f$ is a weak solution to
\begin{equation}\nonumber
-\Delta_S f=\lambda f+kf^{\gamma-1}\quad\hbox{in }D_L.
\end{equation}
By \eqref{barrier}, the right hand side of the above equation
is locally bounded in $D_L$. By interior $W^{2,p}$
estimates, $f\in W^{2,p}_{\rm loc}(D_L)$ for every
$1<p<\infty$, and hence $f\in C^{1,\alpha}_{\rm loc}(D_L)$
for every $\alpha\in(0,1)$ by Sobolev embedding. Applying
interior Schauder estimates and iterating, we obtain
$f\in C^\infty(D_L)$.

By continuity and Lemma \ref{coercivity}, $f$ is invariant under the action
of $O(4)\times O(4)$, and thus depends only on $\theta$.
In particular, for any fixed $\xi,\zeta\in\mathbb S^3$,
\begin{align}\nonumber
f(\cos\theta\,\xi,\sin\theta\,\zeta)
&=f(\cos\theta\,\xi,-\sin\theta\,\zeta)\\
&=f(\cos(-\theta)\,\xi,\sin(-\theta)\,\zeta).
\end{align}
Since $\theta=0$ corresponds to interior points of $D_L$,
the above expression defines a smooth even function of
$\theta$ near $\theta=0$. It follows that $f'(0)=0$.
Moreover, by \eqref{barrier}, $f$ extends continuously to
$\theta=L$ with $f(L)=0$. Thus $f$ is a positive classical
solution to \eqref{angular}.

To prove uniqueness, let $f_1,f_2$ be two positive classical
solutions of \eqref{angular} and let $g=f_1-f_2$. Suppose
$g\not\equiv 0$. Without loss of generality, interchanging
$f_1$ and $f_2$ if necessary, we may assume that
\begin{equation}\nonumber
\max_{[0,L]}\frac{g}{P}=\frac{g(\theta_0)}{P(\theta_0)}>0
\end{equation}
for some $\theta_0\in[0,L)$. Here we used that $g(L)=0$
and $P>0$ on $[0,L]$.

On $\{g>0\}$, since $t^{\gamma-1}$ is decreasing, we have
\begin{equation}\nonumber
(pg')'=-\lambda pg-kp(f_1^{\gamma-1}-f_2^{\gamma-1})
\geq -\lambda pg.
\end{equation}
Thus by \eqref{positiveP},
\begin{equation}\label{ratio}
\left[p(Pg'-P'g)\right]'
=P(pg')'-g(pP')'
\geq (5-\lambda)pPg>0
\end{equation}
in $(0,L)\cap\{g>0\}$. On the other hand, we have
\begin{equation}\nonumber
\left[p(Pg'-P'g)\right](\theta_0)
=p(\theta_0)P(\theta_0)^2
\left(\frac{g}{P}\right)'(\theta_0)=0,
\end{equation}
by the maximality of $g/P$ if $\theta_0>0$, and by
$p(0)=0$ if $\theta_0=0$. Since $g(\theta_0)>0$,
integrating \eqref{ratio} from $\theta_0$ to $\theta$ gives
\begin{equation}\nonumber
\left(\frac{g}{P}\right)'(\theta)
=\frac{p(Pg'-P'g)}{pP^2}(\theta)>0
\end{equation}
for $\theta>\theta_0$ sufficiently close to $\theta_0$,
contradicting the maximality of $g/P$ at $\theta_0$.
Hence $g\equiv 0$.

We now prove \eqref{profileestimate}. Rewriting \eqref{angular}
as
\begin{equation}\nonumber
-(pf')'=p(\lambda f+kf^{\gamma-1}),
\end{equation}
and integrating from $0$ to $\theta$, we have
\begin{equation}\label{integralprofile}
-p(\theta)f'(\theta)
=\int_0^\theta p(t)(\lambda f(t)+kf(t)^{\gamma-1})dt>0,
\end{equation}
for every $\theta\in(0,L)$. In particular, $f'<0$ in $(0,L)$.

Let $h_0>0$ be sufficiently small independent of $L$ and
$\gamma$. For $0<h<2h_0$, we have
\begin{equation}\nonumber
p(L-h)\sim 1,\qquad
\psi_L(L-h)=\int_{L-h}^L 2\sin(2t)dt\sim h.
\end{equation}
Thus by \eqref{barrier}, $f(L-h)\sim h^\beta$. Since
$\beta(\gamma-1)=\beta-2$, we have
\begin{equation}\nonumber
p(L-h)\left(\lambda f(L-h)+kf(L-h)^{\gamma-1}\right)
\sim h^{\beta-2}.
\end{equation}
On the other hand, by \eqref{barrier}, $f$ is uniformly
bounded above and away from zero on $[0,L-2h_0]$. By \eqref{integralprofile}, for $0<h<h_0$,
\begin{align}\nonumber
-f'(L-h)
&\leq C\left(1+\int_h^{2h_0}t^{\beta-2}dt\right)\\
&\leq Ch^{\beta-1}.
\end{align}
For the lower bound, integrating only over $[L-2h,L-h]$
in \eqref{integralprofile}, we have
\begin{equation}\nonumber
-f'(L-h)\geq c\int_h^{2h}t^{\beta-2}dt
\geq ch^{\beta-1}.
\end{equation}
Here we used that $\beta\in(1/2,3/5]$. This proves
\eqref{profileestimate}.

Finally, we show that $u_L$ has locally finite energy.
Extending $f$ by zero outside $D_L$, we have
$f\in H^1(\mathbb S^7)$ since $f\in H^1_0(D_L)$.
By \eqref{homogeneous}, we have
\begin{equation}\nonumber
|\nabla u_L|^2
=\rho^{2\beta-2}\left(\beta^2 f^2+|\nabla_S f|^2\right)
\end{equation}
a.e. in $\RR^8\setminus\{0\}$. Using polar coordinates
and the fact that $\beta\gamma=2\beta-2$, we obtain
\begin{align}\nonumber
&J_\gamma(u_L,B_R\setminus\overline{B_r})\\
&=\int_r^R\rho^{2\beta+5}d\rho
\int_{D_L}\left(\beta^2 f^2+|\nabla_S f|^2+f^\gamma\right)dS\\
&\leq C_\gamma R^{2\beta+6},
\end{align}
where we used Lemma \ref{coercivity} and the fact that
$\mathcal J_L(f)\leq\mathcal J_L(\psi_L^\beta)\leq C_\gamma$
by the estimate in the proof of Lemma \ref{coercivity}.

Let $\eta_r$ be a smooth cutoff function such that
$\eta_r=0$ in $B_r$, $\eta_r=1$ outside $B_{2r}$ and
$|\nabla\eta_r|\leq C/r$. Since $|u_L|\leq C\rho^\beta$,
we have
\begin{align}\nonumber
\int_{B_R}|\nabla(\eta_r u_L)-\nabla u_L|^2
&\leq C\int_{B_{2r}}|\nabla u_L|^2
+\frac{C}{r^2}\int_{B_{2r}}u_L^2\\
&\leq C_\gamma r^{2\beta+6}\rightarrow 0
\end{align}
as $r\rightarrow 0$. Since $\eta_r u_L\rightarrow u_L$
in $L^2(B_R)$, it follows that $u_L\in H^1_{\rm loc}(\RR^8)$
and $J_\gamma(u_L,B_R)<\infty$ for every $R>0$.
The continuity of $u_L$ and the equation in $\Omega_L$
follow directly from \eqref{homogeneous} and
\eqref{angular}.
\end{proof}

\section{The Free Boundary Condition}\label{sec:freeboundary}

In the previous section, for each $L\in I$ we obtained a solution
$u_L$ to \eqref{pde1} which vanishes continuously on $\D\Omega_L$.
We now derive the free boundary condition and use it to determine
the choice of $L$.

Fix $L\in I$ and let $f=f_L$. We first claim that
\begin{equation}\nonumber
\lim_{\theta\rightarrow L^-}\left(f'(\theta)^2-f(\theta)^\gamma\right)
\end{equation}
exists and is finite. We observe that by \eqref{profileestimate}, both
terms in the above limit tend to infinity as $\theta\rightarrow L^-$.
Let
\begin{equation}\nonumber
H(\theta)=f'(\theta)^2-f(\theta)^\gamma+\lambda f(\theta)^2.
\end{equation}
Differentiating the above equality and using \eqref{angular}, we have
\begin{align}\nonumber
H'&=2f'f''-\gamma f^{\gamma-1}f'+2\lambda ff'\\
&=2f'(f''+kf^{\gamma-1}+\lambda f)\\
&=-2af'^2.
\end{align}
It follows from \eqref{profileestimate}, for $0<r<h_0$,
\begin{equation}\nonumber
\int_{L-r}^L |H'(\theta)|d\theta
\leq C\int_0^r h^{2\beta-2}dh
=C\frac{r^\eps}{\eps}<\infty.
\end{equation}
Since $f(L)=0$, this proves the claim. We denote the above limit
by $E(L)$. In particular,
\begin{equation}\label{stress}
E(L)=\lim_{\theta\rightarrow L^-}H(\theta)
=H(L-r)-2\int_0^r a(L-h)f'(L-h)^2dh.
\end{equation}

Let $e_\rho$ and $e_\theta$ be the unit vectors in the $\rho$ and
$\theta$ directions respectively. By \eqref{homogeneous},
\begin{equation}\nonumber
\nabla u_L=\rho^{\beta-1}(\beta f e_\rho+f'e_\theta).
\end{equation}
Using $\beta\gamma=2\beta-2$ and $\lambda=\beta(\beta+6)$,
we have in $\Omega_L$,
\begin{align}\nonumber
|\nabla u_L|^2-u_L^\gamma
&=\rho^{2\beta-2}(\beta^2 f^2+f'^2-f^\gamma)\\
&=\rho^{2\beta-2}(H-6\beta f^2).
\end{align}
It follows that for every $Q\in\D\Omega_L\setminus\{0\}$,
\begin{equation}\nonumber
\lim_{\Omega_L\ni (x,y)\rightarrow Q}
\left(|\nabla u_L(x,y)|^2-u_L(x,y)^\gamma\right)
=|Q|^{2\beta-2}E(L).
\end{equation}
We show in the following lemma that if $u_L$ is a global minimizer
of \eqref{problem}, then necessarily $E(L)=0$.

\begin{lem}\label{firstvariation}
Let $B\subset\RR^8$ be a ball, $\mathcal X\in C_c^\infty(B;\RR^8)$
and $\Phi_t=\mathrm{Id}+t\mathcal X$. Then
\begin{equation}\label{variation}
\left.\frac{d}{dt}J_\gamma(u_L\circ\Phi_t^{-1},B)\right|_{t=0}
=-E(L)\int_{\D\Omega_L\setminus\{0\}}\rho^{2\beta-2}
\mathcal X\cdot\nu\,dS,
\end{equation}
where $\nu$ is the exterior unit normal to $\Omega_L$ and we extend
$\mathcal X$ by zero outside $B$. In particular, $u_L$ is stationary
with respect to inner variations if and only if $E(L)=0$.
\end{lem}

\begin{proof}
Let $u_t=u_L\circ\Phi_t^{-1}$. For $|t|$ sufficiently small,
$\Phi_t$ is a diffeomorphism of $B$ onto itself and $u_t-u_L\in H^1_0(B)$
since $\mathcal X$ is compactly supported in $B$. By a change of
variables, we have
\begin{align}\label{changevariables}
J_\gamma(u_t,B)
&=\int_{B\cap\{u_t>0\}}\left(|\nabla u_t|^2+u_t^\gamma\right)\\
&=\int_{B\cap\Omega_L}
\left(|(I+tD\mathcal X)^{-T}\nabla u_L|^2+u_L^\gamma\right)
\det(I+tD\mathcal X).
\end{align}
Notice that for $|t|\|D\mathcal X\|_{L^\infty}<1/2$, the first
and second derivatives of the integrand with respect to $t$ are
bounded in absolute value by
\begin{equation}\nonumber
C_{\mathcal X}\left(|\nabla u_L|^2+u_L^\gamma\right),
\end{equation}
which is integrable in $B\cap\Omega_L$ by Proposition \ref{profile}.
Differentiating \eqref{changevariables} at $t=0$, we obtain
\begin{align}\nonumber
\left.\frac{d}{dt}J_\gamma(u_t,B)\right|_{t=0}
&=\int_{\Omega_L}\left((|\nabla u_L|^2+u_L^\gamma)\div\mathcal X
-2\nabla u_L\cdot D\mathcal X\nabla u_L\right)\\
&=\int_{\Omega_L} T:D\mathcal X,
\end{align}
where
\begin{equation}\nonumber
T=(|\nabla u_L|^2+u_L^\gamma)I-2\nabla u_L\otimes\nabla u_L,\qquad
T:D\mathcal X=\sum_{i,j=1}^8 T_{ij}\D_j\mathcal X_i.
\end{equation}
By \eqref{pde1}, for each $i=1,\cdots,8$,
\begin{equation}\nonumber
\sum_{j=1}^8\D_j T_{ij}
=(\gamma u_L^{\gamma-1}-2\Delta u_L)\D_i u_L=0
\quad\hbox{in }\Omega_L.
\end{equation}

Suppose first that $0\notin {\rm supp}\,\mathcal X$. For $\tau>0$
sufficiently small, integrating by parts in $\Omega_{L-\tau}$,
we have
\begin{equation}\nonumber
\int_{\Omega_{L-\tau}} T:D\mathcal X
=\int_{\D\Omega_{L-\tau}}(Te_\theta)\cdot\mathcal X\,dS.
\end{equation}
On $\theta=L-\tau$, we compute
\begin{align}\nonumber
\rho^{2-2\beta}Te_\theta
&=(\beta^2 f^2+f'^2+f^\gamma)e_\theta
-2f'(\beta f e_\rho+f'e_\theta)\\
&=(\beta^2 f^2-f'^2+f^\gamma)e_\theta-2\beta ff'e_\rho.
\end{align}
By \eqref{profileestimate},
\begin{equation}\nonumber
|f(L-\tau)f'(L-\tau)|\leq C\tau^{2\beta-1}\rightarrow 0
\end{equation}
as $\tau\rightarrow 0$. Moreover, $f(L-\tau)\rightarrow 0$ and
$f'(L-\tau)^2-f(L-\tau)^\gamma\rightarrow E(L)$. Using
$dS=\rho^6p(L-\tau)d\rho dS_\xi dS_\zeta$ on $\D\Omega_{L-\tau}$
and letting $\tau\rightarrow 0$, by the dominated convergence we obtain
\begin{equation}\nonumber
\int_{\Omega_L}T:D\mathcal X
=-E(L)\int_{\D\Omega_L\setminus\{0\}}
\rho^{2\beta-2}\mathcal X\cdot\nu\,dS.
\end{equation}

For general $\mathcal X$, let $\chi_r$ be a smooth cutoff function
such that $\chi_r=0$ in $B_r$, $\chi_r=1$ outside $B_{2r}$,
$0\leq\chi_r\leq 1$ and $|\nabla\chi_r|\leq C/r$. Applying the
above equality to $\chi_r\mathcal X$, we have
\begin{align}\nonumber
\left|\int_{\Omega_L}T:(\mathcal X\otimes\nabla\chi_r)\right|
&\leq \frac{C_{\mathcal X}}{r}J_\gamma(u_L,B_{2r})\\
&\leq C_{\mathcal X,\gamma}r^{2\beta+5}\rightarrow 0,
\end{align}
where we used the estimate in the proof of Proposition \ref{profile}.
On the other hand,
\begin{equation}\nonumber
\int_{\D\Omega_L\cap B_{2r}}\rho^{2\beta-2}dS
\leq C\int_0^{2r}\rho^{2\beta+4}d\rho\rightarrow 0.
\end{equation}
Now letting $r\rightarrow 0$ we obtain \eqref{variation}.
The last assertion follows by taking $\mathcal X$ supported near
a nonzero free boundary point such that $\mathcal X\cdot\nu\geq 0$
and $\mathcal X\cdot\nu$ is not identically zero on $\D\Omega_L$.
\end{proof}

We now show that there exists some $L\in I$ such that $E(L)=0$.
We first study the dependence of $f_L$ on $L$.

\begin{lem}\label{continuity}
Let $P=1+4\cos(2\theta)-\cos^2(2\theta)$ be as in the proof of
Lemma \ref{coercivity}. For $L,R\in I$, $L<R$, we have
\begin{equation}\label{nested}
0\leq f_R(\theta)-f_L(\theta)
\leq\frac{P(\theta)}{P(L)}f_R(L),\qquad 0\leq\theta\leq L.
\end{equation}
Moreover, for each fixed $\gamma$, $E$ is continuous on $I$.
\end{lem}

\begin{proof}
As in the proof of Proposition \ref{profile}, let $g=f_L-f_R$.
We claim that
\begin{equation}\nonumber
\max_{[0,L]}\frac{g}{P}\leq
\max\left\{0,\frac{g(L)}{P(L)}\right\}.
\end{equation}
Indeed, otherwise $g/P$ attains a positive maximum at some
$\theta_0\in[0,L)$. By \eqref{ratio}, $(g/P)'(\theta)>0$ for
$\theta>\theta_0$ sufficiently close to $\theta_0$, a contradiction.
Since $g(L)=-f_R(L)<0$, we obtain $f_L\leq f_R$ on $[0,L]$.
Applying the same argument to $g=f_R-f_L$, we have
\begin{equation}\nonumber
\frac{f_R(\theta)-f_L(\theta)}{P(\theta)}
\leq\frac{f_R(L)}{P(L)},
\end{equation}
which proves \eqref{nested}.

Extending $f_L$ and $f_R$ by zero to $[0,\pi/2]$, by \eqref{barrier}
we have for $\theta\in[L,R]$,
\begin{equation}\nonumber
f_R(\theta)\leq 2(\cos(2\theta)-\cos(2R))^\beta
\leq C(R-L)^\beta.
\end{equation}
By \eqref{nested} and the fact that $1/2\leq P\leq 4$ on $[0,L]$,
\begin{equation}\nonumber
\|f_R-f_L\|_{L^\infty([0,\pi/2])}\leq C|R-L|^\beta.
\end{equation}

Let $L_j\rightarrow L$ with $L_j\in I$. By the above estimate,
$f_{L_j}$ converges uniformly to $f_L$. For any $0<r<L$,
$f_{L_j}$ is uniformly bounded away from zero on $[0,L-r]$ for
$j$ sufficiently large. It follows from \eqref{integralprofile} that
$f'_{L_j}$ converges to $f'_L$ locally uniformly in $(0,L)$.
In particular, for every fixed $0<h<h_0$,
\begin{equation}\nonumber
f_{L_j}(L_j-h)\rightarrow f_L(L-h),\qquad
f'_{L_j}(L_j-h)\rightarrow f'_L(L-h).
\end{equation}
On the other hand, by \eqref{profileestimate},
\begin{equation}\nonumber
|a(L_j-h)|f'_{L_j}(L_j-h)^2\leq Ch^{-1+\eps}.
\end{equation}
Since $\gamma$ is fixed, the right hand side is integrable on
$(0,h_0)$. By \eqref{stress} and dominated convergence,
$E(L_j)\rightarrow E(L)$.
\end{proof}

\begin{lem}\label{sign}
Fix $0<r<h_0$ and let
\begin{equation}\nonumber
M(L)=\int_0^r f_L'(L-h)^2dh.
\end{equation}
Then
\begin{equation}\label{stressestimate}
\frac{c}{\eps}\leq M(L)\leq\frac{C}{\eps},\qquad
|E(L)+2a(L)M(L)|\leq C,
\end{equation}
where the constants may depend on $r$. Moreover, for $\eta_0$
sufficiently small, we have
\begin{equation}\nonumber
E(\pi/4)\leq 0<E(\pi/4+\delta).
\end{equation}
\end{lem}

\begin{proof}
Let $f=f_L$. By \eqref{profileestimate},
\begin{equation}\nonumber
M(L)\sim\int_0^r h^{2\beta-2}dh
=\frac{r^\eps}{\eps}\sim\frac{1}{\eps},
\end{equation}
for fixed $r$ and $0<\eps\leq 1/5$.
By \eqref{stress}, we have
\begin{align}\nonumber
E(L)+2a(L)M(L)
&=H(L-r)-2\int_0^r(a(L-h)-a(L))f'(L-h)^2dh.
\end{align}
Since $|H(L-r)|\leq C$ by \eqref{profileestimate} and
$|a(L-h)-a(L)|\leq Ch$ for $0<h<r$, we have
\begin{align}\nonumber
|E(L)+2a(L)M(L)|
&\leq C+C\int_0^r hf'(L-h)^2dh\\
&\leq C+C\int_0^r h^\eps dh\leq C.
\end{align}
This proves \eqref{stressestimate}. In particular, since
$a(\pi/4+\delta) = -6\tan(2\delta)$, we have
\begin{equation}\nonumber
E(\pi/4+\delta)\geq 12\tan(2\delta)\frac{c}{\eps} -  C > 0
\end{equation}
for $\eta_0$ sufficiently small, where $\delta$ is fixed as in
Lemma \ref{barriers}.

It remains to show that $E(\pi/4) \leq 0$. Since $a(\pi/4)=0$,
\eqref{stressestimate} only gives that $E(\pi/4)$ is bounded.
Let $L=\pi/4$ and $z(h)=\beta f(L-h)^{1/\beta}$. By \eqref{sharpbarrier},
\begin{equation}\nonumber
z(h)\leq\frac12\cos(2(L-h))=\frac12\sin(2h)\leq h.
\end{equation}
On the other hand, since $1/\beta-1=-\gamma/2$, we have
$z'(h)=-f(L-h)^{-\gamma/2}f'(L-h)>0$ for $0<h<L$. Thus
\begin{align}\label{speed}
f(L-h)^\gamma(z'(h)^2-1)
&=f'(L-h)^2-f(L-h)^\gamma\\
&=H(L-h)-\lambda f(L-h)^2.
\end{align}
Suppose $E(\pi/4)>0$. Letting $h\rightarrow 0^+$, the right hand
side of the above equality converges to $E(\pi/4)>0$. It follows
that $z'(h)>1$ for $h>0$ sufficiently small. Since $z(0)=0$, by
the mean value theorem we have $z(h)>h$, a contradiction.
\end{proof}

\begin{prop}\label{opening}
There exists $L\in I$ such that $E(L)=0$. For any such $L$,
we have
\begin{equation}\label{openingestimate}
0\leq L-\frac{\pi}{4}\leq C\eps,\qquad
-C\leq C_0:=\frac{a(L)}{2\eps}\leq 0.
\end{equation}
\end{prop}

\begin{proof}
The existence of $L$ follows from Lemmas \ref{continuity} and
\ref{sign} by the intermediate value theorem. For any such $L$,
by \eqref{stressestimate} we have
\begin{equation}\nonumber
2|a(L)|M(L)\leq C,\qquad M(L)\geq\frac{c}{\eps}.
\end{equation}
Thus $|a(L)|\leq C\eps$. Since $L\geq\pi/4$, we have
\begin{equation}\nonumber
12\left(L-\frac{\pi}{4}\right)
\leq\int_{\pi/4}^L 12\csc^2(2\theta)d\theta
=-a(L)\leq C\eps,
\end{equation}
which proves \eqref{openingestimate}.
\end{proof}

\section{Energy Comparisons}\label{sec:comparison}

For the rest of the paper we fix $L$ as in Proposition
\ref{opening} and denote $\Omega=\Omega_L$, $u=u_L$ and $f=f_L$.
Let
\begin{equation}\nonumber
w=\beta u^{1/\beta}=\rho z(h),\qquad h=L-\theta,
\end{equation}
where $z(h)=\beta f(L-h)^{1/\beta}$ for $h>0$ and $z(h)=0$
for $h\leq 0$. We note that in $\Omega$ we have
\begin{equation}\nonumber
\nabla w=u^{-\gamma/2}\nabla u,\qquad
u^{\gamma/2}z=\frac{\beta u}{\rho}.
\end{equation}
If $\nabla w=N+zD$ for some vector fields $N$ and $D$
with $|N|=1$, we have
\begin{equation}\label{gradu}
\nabla u=u^{\gamma/2}N+\frac{\beta u}{\rho}D.
\end{equation}

Let $v$ be a competitor for $u$ in a ball $B$. We would like
to complete the square in \eqref{problem} with
\begin{equation}\nonumber
\nabla v-v^{\gamma/2}N-\frac{\beta v}{\rho}D
\quad\hbox{in }\{v>0\}.
\end{equation}
We note that in general we do not have $\{v>0\}\subset\Omega$.
Therefore we need to define $N$ and $D$ in $\RR^8$.

Let $N,D\in L^\infty(\RR^8;\RR^8)$, $|N|=1$ a.e. in $\RR^8$.
Suppose $\div N$ and $\div(D/\rho)$ in the sense of
distributions are functions satisfying
\begin{equation}\label{divbound}
|\div N|\leq\frac C\rho,\qquad \left|\div\left(\frac D\rho\right)\right|\leq\frac C{\rho^2}.
\end{equation}
When completing the square in the energy functional, we will write the energy as the sum of a square, a divergence term and a remainder which depends on $v$ but not on its derivatives. Let
\begin{align}\label{JK}
J_* &= \rho\div N+\eps N\cdot D,\\
K &= -\rho^2\div\left(\frac D\rho\right)-\beta |D|^2.
\end{align}
Let $m=1+\gamma/2$. Notice that $0<m<1$ and $\beta m=\eps$.
For $t>0$ let $g(t)=t^{\gamma/2}$ and let $g(0)=0$.
For $t\geq 0$ we denote
\begin{align}\nonumber
Y(t)&=g(t)N+\frac{\beta t}{\rho}D,\\
Z(t)&=\frac2m t^mN+\frac{\beta t^2}{\rho}D,\\
R(t)&=\frac{\beta K}{\rho^2}t^2-\frac{2J_*}{m\rho}t^m.
\end{align}
Here we omit the dependence on $(x,y)$.

\begin{lem}\label{decomposition}
Let $v\in H^1_{\rm loc}(\RR^8)$, $v\geq 0$ and suppose
$J_\gamma(v,B)<\infty$ for every ball $B\subset\RR^8$. Then
$v^m\in W^{1,1}_{\rm loc}(\RR^8)$ and we have
\begin{equation}\label{identity}
|\nabla v|^2+v^\gamma\chi_{\{v>0\}}=|\nabla v-Y(v)|^2+\div Z(v)+R(v)
\end{equation}
in the sense of distributions in $\RR^8$. Moreover, all the
terms in \eqref{identity} are in $L^1_{\rm loc}(\RR^8)$ and
if $v=u$ a.e. in $\RR^8\setminus B$ for some ball $B$, then
\begin{equation}\label{cancellation}
\int_B\div(Z(v)-Z(u))=0.
\end{equation}
\end{lem}

\begin{proof}
We first claim that
\begin{equation}\nonumber
g(v),\frac{v}{\rho}\in L^2_{\rm loc}(\RR^8).
\end{equation}
The first follows from the assumption on $J_\gamma(v,B)$, and the second follows from Hardy's inequality in $\RR^8$,
\begin{equation}\nonumber
\int_{\RR^8}\frac{\phi^2}{\rho^2}
\leq\frac19\int_{\RR^8}|\nabla\phi|^2,
\end{equation}
applied to $\phi=\eta v$, where
$\eta\in C_c^\infty(\RR^8)$ is identically one on $B$. In particular,
\begin{equation}\nonumber
Y(v)\in L^2_{\rm loc}(\RR^8),\qquad
\frac{v^m}{\rho}=g(v)\frac v\rho\in L^1_{\rm loc}(\RR^8).
\end{equation}

We next show that $v^m\in W^{1,1}_{\rm loc}(\RR^8)$.
Indeed, for $\tau>0$ we have
\begin{equation}\nonumber
\nabla\left((v+\tau)^m-\tau^m\right)=m(v+\tau)^{m-1}\nabla v.
\end{equation}
Since $m-1=\gamma/2<0$ and $\nabla v=0$ a.e. on $\{v=0\}$,
we have
\begin{equation}\nonumber
(v+\tau)^{m-1}|\nabla v|\leq g(v)|\nabla v|
\in L^1_{\rm loc}(\RR^8).
\end{equation}
Moreover, $0\leq (v+\tau)^m-\tau^m\leq v^m$. Letting
$\tau\rightarrow 0$, by the dominated convergence theorem
we obtain
\begin{equation}\nonumber
\nabla v^m=mg(v)\nabla v.
\end{equation}

Now completing the square and using $|N|=1$, we have
\begin{align}\nonumber
|\nabla v|^2+g(v)^2
&=|\nabla v-Y(v)|^2+2Y(v)\cdot\nabla v+g(v)^2-|Y(v)|^2\\
&=|\nabla v-Y(v)|^2+\frac2m N\cdot\nabla v^m+\frac{\beta}{\rho}D\cdot\nabla v^2\\
&\quad-\frac{2\beta}{\rho}v^m N\cdot D-\frac{\beta^2}{\rho^2}v^2|D|^2.
\end{align}
On the other hand, for any $0<r<R$, by \eqref{divbound},
$N$, $D/\rho$ and their divergences are bounded in
$B_R\setminus\overline B_r$. Since $v^m,v^2\in W^{1,1}(B_R)$,
approximating $v^m$ and $v^2$ by smooth functions, we have
in $B_R\setminus\overline B_r$,
\begin{align}\nonumber
\frac2m N\cdot\nabla v^m+\frac{\beta}{\rho}D\cdot\nabla v^2
=\div Z(v)-\frac2m v^m\div N-\beta v^2\div\left(\frac D\rho\right).
\end{align}
Combining the above two equalities and using $\beta m=\eps$,
by \eqref{JK} we obtain \eqref{identity} in
$\RR^8\setminus\{0\}$.

To see that \eqref{identity} holds in $\RR^8$, notice that
\begin{equation}\nonumber
|R(v)|+\frac{|Z(v)|}{\rho}
\leq C_\gamma\left(\frac{v^2}{\rho^2}+\frac{v^m}{\rho}\right)
\in L^1_{\rm loc}(\RR^8).
\end{equation}
Let $\phi\in C_c^\infty(\RR^8)$ and let $\chi_r$ be as in
the proof of Lemma \ref{firstvariation}. Testing
\eqref{identity} against $\phi\chi_r$ and observing that
\begin{equation}\nonumber
\left|\int \phi Z(v)\cdot\nabla\chi_r\right|
\leq C_{\phi,\gamma}\int_{B_{2r}\setminus B_r}
\left(\frac{v^m}{\rho}+\frac{v^2}{\rho^2}\right)\rightarrow 0,
\end{equation}
letting $r\rightarrow 0$ gives \eqref{identity} in $\RR^8$.

Finally, suppose $v=u$ a.e. in $\RR^8\setminus B$. Let
$\eta\in C_c^\infty(\RR^8)$ be identically one in a
neighborhood of $\overline B$. Since $\div(Z(v)-Z(u))$
is locally integrable and vanishes a.e. outside $B$, we have
\begin{equation}\nonumber
\int_B\div(Z(v)-Z(u))
=\int_{\RR^8}\eta\div(Z(v)-Z(u))
=-\int_{\RR^8}(Z(v)-Z(u))\cdot\nabla\eta=0.
\end{equation}
This proves \eqref{cancellation}.
\end{proof}

By Lemma \ref{decomposition}, in order to show that $u$ is a
minimizer, it suffices to choose $N$ and $D$ such that
$\nabla u=Y(u)$ and $R(t)\geq R(u)$ for all $t\geq 0$.
In $\Omega$, since $2-m=1/\beta$, we have
\begin{equation}\nonumber
R'(u)=\frac{2u^{m-1}}{\rho}
\left(\frac{\beta u^{2-m}}{\rho}K-J_*\right)
=\frac{2u^{m-1}}{\rho}(zK-J_*).
\end{equation}
Thus we need $J_*=zK$ in $\Omega$.

\begin{prop}\label{comparison}
Let $N$ and $D$ be as in Lemma \ref{decomposition}. Suppose
there exists $\kappa>0$ such that
\begin{align}\label{conditions}
K&\geq\kappa &&\hbox{a.e. in }\RR^8,\\
\nabla w&=N+zD,\quad J_*=zK &&\hbox{a.e. in }\Omega,\\
J_*&\leq 0 &&\hbox{a.e. in }\RR^8\setminus\Omega.
\end{align}
Then for every ball $B$ and every $v\geq 0$ with $v-u\in H^1_0(B)$,
\begin{equation}\label{comparisonestimate}
J_\gamma(v,B)-J_\gamma(u,B)\geq\int_B|\nabla v-Y(v)|^2+\beta\kappa\int_B\frac{|v-u|^2}{\rho^2}.
\end{equation}
\end{prop}

\begin{proof}
We may assume $J_\gamma(v,B)<\infty$. Otherwise there is
nothing to prove. Since $v-u\in H^1_0(B)$, extending $v$ by
$u$ outside $B$, we have $v\in H^1_{\rm loc}(\RR^8)$.
Moreover, by Proposition \ref{profile}, $v$ has locally
finite energy.

By \eqref{conditions} and \eqref{gradu}, $\nabla u=Y(u)$ in
$\Omega$. On the other hand, $\nabla u=0=Y(u)$ a.e. on
$\{u=0\}$. It follows from \eqref{identity} and \eqref{cancellation} that
\begin{equation}\nonumber
J_\gamma(v,B)-J_\gamma(u,B)
=\int_B|\nabla v-Y(v)|^2+\int_B(R(v)-R(u)).
\end{equation}

In $\Omega$, since $0<m<1$, for any $t\geq 0$ we have
\begin{equation}\nonumber
t^m-u^m\leq mu^{m-1}(t-u).
\end{equation}
Using $J_*=zK$ and $K\geq\kappa$, we obtain
\begin{align}\nonumber
R(t)-R(u)&=\frac{\beta K}{\rho^2}\left(t^2-u^2-\frac2m u^{2-m}(t^m-u^m)\right)\\
&\geq\frac{\beta K}{\rho^2}\left(t^2-u^2-2u(t-u)\right)
=\frac{\beta K}{\rho^2}(t-u)^2.
\end{align}
On the other hand, on $\{u=0\}$, since $J_*\leq 0$ we have
\begin{equation}\nonumber
R(t)-R(u)=\frac{\beta K}{\rho^2}t^2-\frac{2J_*}{m\rho}t^m
\geq\frac{\beta K}{\rho^2}t^2.
\end{equation}
Taking $t=v$ and integrating over $B$ gives
\eqref{comparisonestimate}.
\end{proof}

\section{Boundary Estimates}\label{sec:expansion}

Recall that $w=\rho z(h)$, $h=L-\theta$. Let $e_h=-e_\theta$.
By \eqref{conditions}, once $N$ is chosen, in $\Omega$ we have
\begin{equation}\nonumber
D=\frac{\nabla w-N}{z}=e_\rho+\frac{z'e_h-N}{z}.
\end{equation}
Since $z(0)=0$, in order to compute the limit of $D$ as
$h\rightarrow 0^+$ we need a second order expansion of $z$
at $h=0$. In this section we prove the following proposition.

\begin{prop}\label{expansion}
Let $C_0=a(L)/(2\eps)$ be as in Proposition \ref{opening}.
For $0<h<h_0$, taking $h_0$ smaller if necessary, we have
\begin{align}\label{secondorder}
|z(h)-h-C_0h^2| &\leq Ch^3,\\
|z'(h)-1-2C_0h| &\leq Ch^2,\\
|z''(h)-2C_0| &\leq Ch,
\end{align}
where $C$ and $h_0$ are independent of $\gamma$.
\end{prop}

We first write down the equation satisfied by $z$. Let
\begin{equation}\nonumber
s=\beta\gamma=2\beta-2,\qquad A(h)=a(L-h).
\end{equation}
Since $u=\beta^{-\beta}w^\beta$ in $\Omega$, by \eqref{pde}
we have
\begin{align}\nonumber
\beta^{1-\beta}w^{\beta-2}
\left(w\Delta w+(\beta-1)|\nabla w|^2\right)
&=\Delta u=-ku^{\gamma-1}\\
&=-k\beta^{2-\beta}w^{\beta-2}.
\end{align}
Since $-k\beta=\beta-1=s/2$, we obtain
\begin{equation}\label{wequation}
\Delta w=\frac{s}{2w}(1-|\nabla w|^2)\quad\hbox{in }\Omega.
\end{equation}
On the other hand, since $w=\rho z(h)$ and $h=L-\theta$,
we have
\begin{equation}\nonumber
\nabla w=ze_\rho+z'e_h,\qquad \Delta w=\frac1\rho(z''-Az'+7z).
\end{equation}
Substituting the above equalities into \eqref{wequation},
we obtain
\begin{equation}\label{zequation}
z''-Az'+7z=\frac{s}{2z}(1-z^2-z'^2).
\end{equation}

\begin{proof}[Proof of Proposition \ref{expansion}]
By \eqref{profileestimate}, for $0<h<h_0$ we have
\begin{equation}\nonumber
z(h)\sim h,\qquad z'(h)\sim 1.
\end{equation}
Recall that $s=2\beta-2=\eps-1$. By the same computation
as in \eqref{speed}, we have
\begin{equation}\nonumber
z^s(z'^2-1)
=\beta^s\left(f'(L-h)^2-f(L-h)^\gamma\right)
\rightarrow\beta^s E(L)=0
\end{equation}
as $h\rightarrow 0^+$. Multiplying \eqref{zequation} by $2z^sz'$, we obtain
\begin{equation}\nonumber
\left[z^s(z'^2-1)\right]'
=2Az^sz'^2-(14+s)z^{s+1}z'.
\end{equation}
Integrating from $0$ to $h$, we have
\begin{equation}\label{speedidentity}
z'^2-1
=2z^{-s}\int_0^h Az^sz'^2\,dr
-\frac{14+s}{s+2}z^2,
\end{equation}
where the functions in the integral are evaluated at $r$.

Since $|A(h)|\leq C(\eps+h)$ by \eqref{openingestimate},
it follows that
\begin{align}\nonumber
|z'^2-1|
&\leq Ch^{-s}\int_0^h(\eps+r)r^s\,dr+Ch^2\\
&\leq C\left(\frac{\eps}{s+1}h+h^2\right)
\leq Ch.
\end{align}
Here we used that $s+1=\eps$. In particular,
$z'=1+O(h)$ and $z=h+O(h^2)$.

Applying \eqref{speedidentity} again, since
$Az'=A(0)+O(h)$, we obtain
\begin{align}\nonumber
z'^2-1
&=2A(0)z^{-s}\int_0^h z^sz'\,dr+O(h^2)\\
&=\frac{2A(0)}{s+1}z+O(h^2)\\
&=4C_0z+O(h^2).
\end{align}
Thus $z'=1+2C_0h+O(h^2)$. Integrating, we have
\begin{equation}\nonumber
z=h+C_0h^2+O(h^3).
\end{equation}
Finally, by \eqref{zequation},
\begin{align}\nonumber
z''&=Az'-7z+\frac{s}{2z}(1-z^2-z'^2)\\
&=A(0)-2sC_0+O(h)=2C_0+O(h),
\end{align}
where we used that $A(0)=2\eps C_0$.
\end{proof}
As a consequence of Proposition \ref{expansion}, we have the
following corollary.

\begin{cor}\label{normal}
Let $Q\in\D\Omega\setminus\{0\}$ and let $\nu$ be the interior unit normal at $Q$. Then as $\tau\rightarrow 0^+$,
\begin{equation}\label{normalexpansion}
u(Q+\tau\nu)=\beta^{-\beta}\tau^\beta+O_{Q,\gamma}(\tau^{\beta+1})
=\beta^{-\beta}\tau^\beta+o(\tau^{2-\beta}).
\end{equation}
Moreover, $k^{-1/(2-\gamma)}u$ is a viscosity solution in the sense of Definition 4.1 in \cite{DeSilvaSavin}.
\end{cor}

\begin{proof}
Let $Q=R(\cos L\,\xi,\sin L\,\zeta)$ for some $R>0$ and
$\xi,\zeta\in\mathbb S^3$. Then
$\nu=(\sin L\,\xi,-\cos L\,\zeta)$. For $\tau>0$
sufficiently small, writing
\begin{equation}\nonumber
Q+\tau\nu=\rho(\cos(L-h)\,\xi,\sin(L-h)\,\zeta),
\end{equation}
we have $\rho\cos h=R$ and $\rho\sin h=\tau$. In particular,
$h\leq\tau/R$. By Proposition \ref{expansion},
\begin{equation}\nonumber
w(Q+\tau\nu)=\rho z(h)=\rho(\sin h+O(h^2))=\tau+O(\tau^2/R).
\end{equation}
Since $u=\beta^{-\beta}w^\beta$, we obtain
\begin{equation}\nonumber
u(Q+\tau\nu)=\beta^{-\beta}\tau^\beta(1+O(\tau/R)).
\end{equation}
This proves \eqref{normalexpansion} since
$\beta+1>2-\beta$.

Let $U=k^{-1/(2-\gamma)}u$. By \eqref{pde} we have
$\Delta U=-U^{\gamma-1}$ in $\Omega$. Moreover, since
$k\beta=1-\beta$, by \eqref{normalexpansion},
\begin{equation}\nonumber
U(Q+\tau\nu)=c_0\tau^\beta+o(\tau^{2-\beta}),\qquad
c_0=k^{-1/(2-\gamma)}\beta^{-\beta}
=[\beta(1-\beta)]^{-1/(2-\gamma)}.
\end{equation}
Here the exponent $\gamma$ in \cite{DeSilvaSavin} corresponds
to $-\gamma$ in our notation.

Suppose $U$ is touched from below at $Q$ by
\begin{equation}\nonumber
c_0d^\beta+\mu d^{2-\beta}
\end{equation}
for some $\mu>0$, where $d$ is the distance to the $\D B$ in $B$, extended by zero outside $B$, and
$Q\in\D B$. Since $B$ is locally contained in $\Omega$ near
$Q$, $\D B$ is tangent to $\D\Omega$ at $Q$ and $\nu$ is
also the interior unit normal to $\D B$ at $Q$. For
$\tau>0$ sufficiently small, $d(Q+\tau\nu)=\tau$ and
\begin{equation}\nonumber
c_0\tau^\beta+\mu\tau^{2-\beta}\leq U(Q+\tau\nu)
=c_0\tau^\beta+o(\tau^{2-\beta}).
\end{equation}
Subtracting $c_0\tau^\beta$, dividing by $\tau^{2-\beta}$
and letting $\tau\rightarrow 0^+$, we obtain $\mu\leq 0$,
a contradiction.

Similarly, suppose $U$ is touched from above at $Q$ by the
above function with $\mu<0$, where now $d$ is the distance
to $\D B$ outside $B$, extended by zero in $B$. In this case
$B$ is locally contained in $\{u=0\}$ near $Q$ and $\nu$ is
the exterior unit normal to $\D B$ at $Q$. Thus
$d(Q+\tau\nu)=\tau$ and the same argument gives $\mu\geq 0$,
a contradiction.

Finally, we claim that any ball $B$ with $0\in\D B$ intersects
both $\Omega$ and the interior of $\{u=0\}$ in any neighborhood
of the origin. Indeed, let $B=B_{|b|}(b)$, $b\neq 0$. Since
$\Omega$ is open and invariant under $q\mapsto -q$, there
exists $q\in\Omega\cap\mathbb S^7$ such that $b\cdot q>0$.
For $0<t<2b\cdot q$ we have
\begin{equation}\nonumber
|tq-b|^2=|b|^2+t^2-2t b\cdot q<|b|^2,
\end{equation}
and hence $tq\in B\cap\Omega$. The same argument applies to
the interior of $\{u=0\}$. This proves the claim and rules
out both cases at the origin.
\end{proof}

\section{Proof of Theorem \ref{ThmA}}\label{sec:fields}

By Proposition \ref{comparison}, it suffices to construct two
bounded vector fields $N$ and $D$ satisfying \eqref{divbound} and
\eqref{conditions} with $|N|=1$. Recall that $w=\rho z(h)$,
$h=L-\theta$ and $e_h=-e_\theta$. In $\Omega$ we have
\begin{equation}\nonumber
\nabla w=ze_\rho+z'e_h=N+zD.
\end{equation}
Once $N$ is chosen, $D$ is determined in $\Omega$. Moreover,
by Proposition \ref{expansion}, $z(0)=0$ and $z'(0^+)=1$. Since
we want $D$ to be bounded, we need $N\rightarrow e_h$ as
$h\rightarrow 0^+$.

We first construct $N$. For $0\leq\theta\leq\pi/2$, let
\begin{equation}\nonumber
X=\cos(2\theta),\qquad S=\sin(2\theta),\qquad
a_0=\cos(2L),\qquad S_0=\sin(2L),\qquad \psi=X-a_0.
\end{equation}
We regard $X$, $S$ and $\psi$ as functions of $h=L-\theta$.
In particular, $\psi(0)=0$, $\psi>0$ in $\Omega$ and
$\psi<0$ in the interior of $\{u=0\}$.

Notice that for any $\ell>0$, away from the origin the free
boundary is given by the zero level set of
\begin{equation}\nonumber
F(x,y)=\rho^{2\ell}\psi.
\end{equation}
Moreover, $\nabla F$ points in the direction of the interior unit
normal on $\D\Omega\setminus\{0\}$. We therefore take
\begin{equation}
    N=\frac{\nabla F}{|\nabla F|}.
\end{equation}
Indeed, differentiating in $\rho$ and
$h$ respectively, we have
\begin{equation}\nonumber
\nabla F=2\rho^{2\ell-1}(\ell\psi e_\rho+S e_h).
\end{equation}
Writing $N=N_\rho e_\rho+ N_h e_h$, we have
\begin{equation}\label{Nchoice}
N_\rho=\frac{\ell\psi}{n},\qquad N_h=\frac{S}{n},\qquad
n=(S^2+\ell^2\psi^2)^{1/2}.
\end{equation}
We will determine the choice of $\ell$ by computing $\div N$.

Let $D=D_\rho e_\rho+ D_h e_h$, where $D_\rho$ and $D_h$
are functions of $h$. Recall that
$A(h)=a(L-h)$. Since the volume element in these coordinates
is $\rho^7p(L-h)d\rho dh dS_\xi dS_\zeta$, we have for
$0<\theta<\pi/2$, $\theta\neq L$,
\begin{align}\label{divform}
\rho\div N&=7N_\rho+N_h'-AN_h,\\
\rho^2\div\left(\frac D\rho\right)
&=6D_\rho+D_h'-AD_h.
\end{align}

\begin{lem}\label{unitfield}
Let $\ell=7/4$. Then $N$ given by \eqref{Nchoice} is smooth
in $\RR^8\setminus\{0\}$, $|N|=1$ and
\begin{equation}\label{divN}
n\rho\div N=\psi G-6a_0,
\end{equation}
where
\begin{equation}\nonumber
G=\frac18+\frac{\ell^2}{n^2}
\left(\frac{33}{8}\psi^2-2a_0\psi\right)\geq\frac1{16}.
\end{equation}
\end{lem}

\begin{proof}
We note that for any $\ell>0$, $n>0$ on $[0,\pi/2]$ since
$\psi$ and $S$ do not vanish at the same point. Moreover,
\begin{equation}\nonumber
X=\frac{|x|^2-|y|^2}{\rho^2},\qquad
S e_h=\frac{\rho}{2}\nabla X.
\end{equation}
So $N$ is smooth in $\RR^8\setminus\{0\}$ and $|N|=1$.

We first compute $\div N$ for general $\ell>0$. Since
$X'=\psi'=2S$ and $S'=-2X$, we have
\begin{align}\nonumber
nn'&=SS'+\ell^2\psi\psi'=2S(\ell^2\psi-X),\\
nN_h'&=S'-\frac{Sn'}n
=-2X-\frac{2S^2}{n^2}(\ell^2\psi-X).
\end{align}
By \eqref{divform} and the fact that $A=6X/S$,
\begin{align}\nonumber
n\rho\div N
&=7\ell\psi-2X-\frac{2S^2}{n^2}(\ell^2\psi-X)-6X\\
&=7\ell\psi-8X-2(\ell^2\psi-X)
+\frac{2\ell^2\psi^2}{n^2}(\ell^2\psi-X)\\
&=(7\ell-6-2\ell^2)\psi-6a_0
+\frac{2\ell^2\psi^2}{n^2}\left((\ell^2-1)\psi-a_0\right),
\end{align}
where we used $S^2=n^2-\ell^2\psi^2$ and $X=\psi+a_0$.
We observe that
\begin{equation}\nonumber
7\ell-6-2\ell^2=\frac18-2\left(\ell-\frac74\right)^2.
\end{equation}
Taking $\ell=7/4$, we obtain \eqref{divN}.

It remains to show that $G\geq 1/16$. Since $|a_0|\leq 1/10$
and $X^2\leq 2\psi^2+2a_0^2$, we have
\begin{align}\nonumber
n^2&=1-X^2+\ell^2\psi^2
\geq 1-2a_0^2+(\ell^2-2)\psi^2\geq\frac12,\\
n^2&\leq 1+2\ell^2(1+a_0^2)<9.
\end{align}
In particular,
\begin{equation}\label{nbound}
\frac1{\sqrt{2}}\leq n\leq 3.
\end{equation}
On the other hand,
\begin{equation}\nonumber
\frac{33}{8}\psi^2-2a_0\psi
=\frac{33}{8}\left(\psi-\frac{8a_0}{33}\right)^2
-\frac{8a_0^2}{33}\geq-\frac{a_0^2}{4}.
\end{equation}
Combining the above two inequalities, we have
$G\geq 1/8-\ell^2a_0^2/2>1/16$.
\end{proof}

We now fix $\ell=7/4$. Recall that
$2\eps C_0=a(L)=6a_0/S_0$. Thus by \eqref{JK}
and \eqref{divN},
\begin{equation}\label{Jstar}
nJ_*=\psi G+\eps\left(\ell\psi D_\rho+SD_h-2C_0S_0\right).
\end{equation}
We first determine $D$ in $\Omega$.

\begin{lem}\label{inside}
For $h>0$, let
\begin{equation}\label{insideD}
D_\rho=1-\frac{N_\rho}{z},\qquad D_h=\frac{z'-N_h}{z}.
\end{equation}
Then $D$ is bounded in $\Omega$ and as $h\rightarrow 0^+$,
\begin{equation}\label{trace}
D_\rho=-\frac52+O(h),\qquad D_h=2C_0+O(h).
\end{equation}
Moreover, for $\eta_0$ sufficiently small, we have in $\Omega$,
\begin{equation}\nonumber
\nabla w=N+zD,\qquad J_*=zK,\qquad \frac1{3072}\leq K\leq C.
\end{equation}
\end{lem}

\begin{proof}
By \eqref{insideD},
\begin{equation}\nonumber
N+zD=(N_\rho+zD_\rho)e_\rho+(N_h+zD_h)e_h=ze_\rho+z'e_h=\nabla w.
\end{equation}
In particular, $D=(\nabla w-N)/z$ is smooth in $\Omega$.
We first show that $J_*=zK$. Since $z=w/\rho$, taking the
divergence of the above equality, we have
\begin{align}\nonumber
\rho\Delta w
&=\rho\div N+\rho w\div\left(\frac D\rho\right)+\nabla w\cdot D\\
&=\rho\div N+z\rho^2\div\left(\frac D\rho\right)+N\cdot D+z|D|^2.
\end{align}
On the other hand, by \eqref{wequation} and $|N|=1$,
\begin{align}\nonumber
\rho\Delta w&=\frac{s}{2z}(1-|N+zD|^2)\\
&=-sN\cdot D-\frac{s}{2}z|D|^2.
\end{align}
Comparing the above two equalities and using $1+s=\eps$ and
$1+s/2=\beta$, we obtain
\begin{equation}\nonumber
\rho\div N+\eps N\cdot D
=z\left(-\rho^2\div\left(\frac D\rho\right)-\beta|D|^2\right),
\end{equation}
which by \eqref{JK} gives $J_*=zK$.

We now prove \eqref{trace}. For $h>0$ sufficiently small,
we have
\begin{equation}\nonumber
\psi=\cos(2(L-h))-\cos(2L)=2S_0h+O(h^2),\qquad n=S_0+O(h).
\end{equation}
By \eqref{Nchoice},
\begin{equation}\nonumber
N_\rho=2\ell h+O(h^2),\qquad 1-N_h=\frac{N_\rho^2}{1+N_h}=O(h^2).
\end{equation}
It follows from Proposition \ref{expansion} that
\begin{align}\nonumber
D_\rho&=1-\frac{2\ell h+O(h^2)}{h+C_0h^2+O(h^3)}
=1-2\ell+O(h)=-\frac52+O(h),\\
D_h&=\frac{1+2C_0h+O(h^2)-(1+O(h^2))}{h+C_0h^2+O(h^3)}
=2C_0+O(h),
\end{align}
which proves \eqref{trace}.

By Lemma \ref{barriers}, since $z=\beta f^{1/\beta}$ and
$1/2<\beta\leq 3/5$, we have
\begin{equation}\label{zbound}
\frac{\psi}{32}\leq\beta 4^{-1/\beta}\psi\leq z
\leq\beta 2^{1/\beta}\psi\leq 32\psi.
\end{equation}
For $h\geq h_0$, $z$ is uniformly bounded away from zero.
Moreover, by \eqref{barrier} and \eqref{integralprofile}, for
$0<\theta\leq L-h_0$,
\begin{equation}\nonumber
0<-f'(\theta)\leq\frac{C}{p(\theta)}\int_0^\theta p(t)dt
\leq C\theta,
\end{equation}
where we used that $p(\theta)\sim\theta^3$ on the above interval.
It follows that $z'=-f^{-\gamma/2}f'$ is bounded there. Combining
this with \eqref{trace} and decreasing $h_0$ if necessary, we
obtain $|D|\leq C$ in $\Omega$.

Finally, we estimate $K$. Since $K=J_*/z$ and $z\sim\psi$,
in view of \eqref{Jstar} it suffices to show that
\begin{equation}\nonumber
|\ell\psi D_\rho+SD_h-2C_0S_0|\leq C\psi
\end{equation}
with $C$ independent of $\gamma$. Away from the free boundary this follows from the boundedness of $D$. Near the free boundary, by
\eqref{trace},
\begin{align}\nonumber
\ell\psi D_\rho+SD_h-2C_0S_0
&=\ell\psi D_\rho+(S-S_0)D_h+S_0(D_h-2C_0) =O(h),
\end{align}
which gives the desired estimate since $\psi\sim h$.

By \eqref{Jstar} and Lemma \ref{unitfield}, taking $\eta_0$
sufficiently small, we have
\begin{equation}\nonumber
\frac{\psi}{32}\leq\left(\frac1{16}-C\eps\right)\psi
\leq nJ_*\leq C\psi.
\end{equation}
By \eqref{nbound} and \eqref{zbound}, we conclude that
\begin{equation}\nonumber
\frac1{3072}\leq\frac{\psi}{96z}\leq\frac{J_*}{z}=K\leq C.
\end{equation}
\end{proof}

We are left with extending $D$ to $\{u=0\}$.
By \eqref{trace}, we may take $D_\rho=-5/2$ for $h<0$.
To determine $D_h$, write $D_h=-SV$, where
$V(0)=-2C_0/S_0\geq 0$. By \eqref{JK} and \eqref{divform},
we have
\begin{align}\nonumber
K&=-6D_\rho-D_h'+AD_h-\beta(D_\rho^2+D_h^2)\\
&=15-\frac{25}{4}\beta-8XV+SV'-\beta S^2V^2.
\end{align}
Since $X\leq 0$ for $h<0$, the last three terms are
nonnegative in sum provided that $V\geq 0$ and
$V'=2SV^2$. Recalling that $\psi'=2S$ and $\psi(0)=0$,
we take
\begin{equation}\nonumber
V=\frac{V(0)}{1-V(0)\psi}.
\end{equation}
It remains to verify that $J_*\leq 0$.

\begin{lem}\label{outside}
For $h<0$, let
\begin{equation}\nonumber
D_\rho =-\frac52,\qquad D_h=-\frac{SV(0)}{1-V(0)\psi}.
\end{equation}
Then $D$ is bounded and extends continuously across
$\D\Omega\setminus\{0\}$. Moreover, for $\eta_0$ sufficiently
small, we have
\begin{equation}\nonumber
J_*\leq 0,\qquad \frac{45}{4}\leq K\leq C
\quad\hbox{in }\{h<0\}.
\end{equation}
With the above extension, \eqref{divbound} holds in the sense
of distributions in $\RR^8$.
\end{lem}

\begin{proof}
Let $V=V(0)/(1-V(0)\psi)$. Since $V(0)\geq 0$ and $\psi<0$, we have
$0\leq V\leq V(0)\leq C$. In particular $D$ is bounded and
\begin{equation}\nonumber
\lim_{h\rightarrow 0^-}D_h(h)=-S_0V(0)=2C_0.
\end{equation}
By \eqref{trace}, $D$ extends continuously across
$\D\Omega\setminus\{0\}$. By the above computation, using
$V'=2SV^2$ and $\beta\leq 3/5$, we have
\begin{equation}\nonumber
K=15-\frac{25}{4}\beta-8XV+(2-\beta)S^2V^2
\geq 15-\frac{25}{4}\cdot\frac35=\frac{45}{4}.
\end{equation}
The upper bound follows from the boundedness of $V$.

To show that $J_*\leq 0$, we first note that $V$ and $V'$
are uniformly bounded. Thus $D_h=2C_0+O(|h|)$ near
the free boundary, and as in the proof of Lemma
\ref{inside}, we have
\begin{equation}\nonumber
|\ell\psi D_\rho+SD_h-2C_0S_0|\leq C|\psi|.
\end{equation}
Since $\psi<0$, by \eqref{Jstar} and Lemma
\ref{unitfield}, taking $\eta_0$ sufficiently small,
we obtain
\begin{equation}\nonumber
nJ_*\leq\psi\left(\frac1{16}-C\eps\right)\leq 0.
\end{equation}

Finally, we verify \eqref{divbound}. We note that $N$ is smooth
away from the origin by Lemma \ref{unitfield}. Moreover,
\begin{equation}\nonumber
D=\frac{\nabla w-N}{z}\quad\hbox{in }\Omega,\qquad
D=-\frac52e_\rho-\frac{\rho}{2}V\nabla X\quad\hbox{in }\{h<0\}.
\end{equation}
Therefore $D$ is smooth away from the free boundary, including at
$\theta=0$ and $\theta=\pi/2$. By \eqref{divN}, \eqref{nbound}
and the bounds on $K$ in the two domains, we have
\begin{equation}\nonumber
|\rho\div N|\leq C,\qquad
\left|\rho^2\div\left(\frac D\rho\right)\right|
=\left|K+\beta|D|^2\right|\leq C
\end{equation}
away from the free boundary.

Let $F=N$ or $D/\rho$ and $\phi\in C_c^\infty(\RR^8\setminus\{0\})$.
Integrating by parts in $\{h>\tau\}$ and $\{h<-\tau\}$ respectively
and adding the two equalities, we obtain
\begin{align}\nonumber
&\int_{\{|h|>\tau\}}\left(F\cdot\nabla\phi+\phi\div F\right)\\
&\qquad=-\int_{\{h=\tau\}}\phi F\cdot e_h\,dS
+\int_{\{h=-\tau\}}\phi F\cdot e_h\,dS.
\end{align}
Since $F$ is continuous across $\D\Omega\setminus\{0\}$, the right
hand side of the above equality converges to zero as $\tau\rightarrow 0$.
By dominated convergence theorem,
\begin{equation}\nonumber
\int_{\RR^8} F\cdot\nabla\phi=-\int_{\RR^8}\phi\div F.
\end{equation}
For $\phi\in C_c^\infty(\RR^8)$, applying the above equality to
$\chi_r\phi$ with $\chi_r$ as in the proof of Lemma \ref{firstvariation},
we have
\begin{equation}\nonumber
\left|\int_{\RR^8}\phi F\cdot\nabla\chi_r\right|
\leq\frac{C_\phi}{r}\int_{B_{2r}\setminus B_r}|F|
\leq C_\phi(r^7+r^6)\rightarrow 0.
\end{equation}
Since $\rho^{-1},\rho^{-2}\in L^1_{\rm loc}(\RR^8)$, letting
$r\rightarrow 0$ gives the desired result.
\end{proof}

\begin{proof}[Proof of Theorem \ref{ThmA}]
Let $L$ be as in Proposition \ref{opening} and $u=u_L$ be given
by \eqref{homogeneous}. By Proposition \ref{profile}, $u$ is
$\beta$-homogeneous, invariant under the action of $O(4)\times O(4)$
and has locally finite energy. Moreover,
\begin{equation}\nonumber
\{u>0\}=\Omega_L=\{(x,y):|y|<|x|\tan L\},
\end{equation}
and by \eqref{openingestimate},
\begin{equation}\nonumber
0\leq L-\frac{\pi}{4}\leq C\eps
=C\frac{2+\gamma}{2-\gamma}\leq C(2+\gamma).
\end{equation}

Notice that once $\delta$ is fixed as in Lemma \ref{barriers},
the bounds on $C_0$ in Proposition \ref{opening} and the estimates
in Proposition \ref{expansion} are independent of $\gamma$ and of
the choice of $L$ satisfying $E(L)=0$. Taking $\eta_0$
sufficiently small, by Lemmas \ref{unitfield}, \ref{inside} and
\ref{outside}, $N$ and $D$ satisfy the assumptions of Proposition
\ref{comparison} with $\kappa=1/3072$. It follows from
\eqref{comparisonestimate} that for every ball $B\subset\RR^8$
and every $v\geq 0$ with $v-u\in H^1_0(B)$,
\begin{equation}\nonumber
J_\gamma(v,B)-J_\gamma(u,B)
\geq\frac{\beta}{3072}\int_B\frac{|v-u|^2}{\rho^2}.
\end{equation}
In particular, $u$ is a global minimizer of \eqref{problem}.
\end{proof}

As a consequence of \eqref{energyestimate}, we have the following
stability estimate for inner variations.

\begin{cor}\label{stability}
Let $u$ be as in Theorem \ref{ThmA}, $B\subset\RR^8$ be a ball,
$\mathcal X\in C_c^\infty(B;\RR^8)$ and $\Phi_t=\mathrm{Id}+t\mathcal X$.
Then
\begin{equation}\nonumber
\frac12\left.\frac{d^2}{dt^2}J_\gamma(u\circ\Phi_t^{-1},B)\right|_{t=0}
\geq\frac{\beta}{3072}\int_B\frac{|\mathcal X\cdot\nabla u|^2}{\rho^2}.
\end{equation}
\end{cor}

\begin{proof}
Let $u_t=u\circ\Phi_t^{-1}$ and $J(t)=J_\gamma(u_t,B)$.
As in the proof of Lemma \ref{firstvariation}, by
\eqref{changevariables}, $J$ is twice continuously differentiable
for $|t|$ sufficiently small. Since $E(L)=0$, by \eqref{variation}
we have $J'(0)=0$. Moreover, $u_t-u\in H^1_0(B)$. By
\eqref{energyestimate}, for $t\neq 0$ sufficiently close to zero,
\begin{equation}\nonumber
\frac{J(t)-J(0)}{t^2}
\geq\frac{\beta}{3072}\int_B\frac1{\rho^2}
\left|\frac{u_t-u}{t}\right|^2.
\end{equation}
Differentiating $\Phi_t(\Phi_t^{-1}(x,y))=(x,y)$ at $t=0$,
we have
\begin{equation}\nonumber
\left.\frac{d}{dt}\Phi_t^{-1}(x,y)\right|_{t=0}=-\mathcal X(x,y).
\end{equation}
Since $u$ is smooth away from $\D\Omega$ and $\D\Omega$ has
Lebesgue measure zero, it follows that
\begin{equation}\nonumber
\frac{u_t-u}{t}\rightarrow-\mathcal X\cdot\nabla u
\quad\hbox{a.e. in }B.
\end{equation}
Letting $t\rightarrow 0$, by Fatou's lemma we obtain
\begin{equation}\nonumber
\frac12J''(0)=\lim_{t\rightarrow 0}\frac{J(t)-J(0)}{t^2}
\geq\frac{\beta}{3072}\int_B\frac{|\mathcal X\cdot\nabla u|^2}{\rho^2}.
\end{equation}
\end{proof}

\section*{Acknowledgment}
The author would like to thank Professor Hui Yu for suggesting this problem  during the AIM Workshop on Time-dependent Bernoulli-type free boundary problems in February 2026.\\

\textit{AI Disclosure:} The author used ChatGPT 6.3 Astra in developing and checking parts of this work. The main theorem has  been formalized in Lean, relying only on the published results listed in the repository. The formalization is available at \href{https://github.com/alviszahl/Singular-Alt-Phillips-Minimizers-in-Dimension-Eight}{\textit{https://github.com/alviszahl/Singular-Alt-Phillips-Minimizers-in-Dimension-Eight}}.  

\bibliographystyle{amsplain}
\bibliography{bib.bib}

\end{document}